\documentclass[11pt]{amsart}
\usepackage[T1]{fontenc}
\usepackage{amsmath,amssymb,mathtools}
\usepackage[hidelinks]{hyperref}

\newtheorem{theorem}{Theorem}[section]
\newtheorem{proposition}[theorem]{Proposition}
\newtheorem{lemma}[theorem]{Lemma}
\newtheorem{corollary}[theorem]{Corollary}
\newtheorem*{backgroundtheorem}{Theorem}
\theoremstyle{remark}
\newtheorem*{remark}{Remark}
\newcommand{\R}{\mathbb R}
\newcommand{\dd}{\,\mathrm d}
\newcommand{\ess}{\mathrm{ess}}
\newcommand{\disc}{\mathrm{disc}}

\title[Quantum layer conjecture and a theorem of White]
{Quantum layer conjecture\\ and a theorem of White}
\date{December 28, 2026}

\author{Bobo Hua}
\address{School of Mathematical Sciences, LMNS, Fudan University,\newline Shanghai 200433, China} \email[Bobo Hua]{bobohua@fudan.edu.cn}

 \author{Zhiqin Lu} \address{Department of
Mathematics, University of California,
Irvine,  CA 92697, USA} \email[Zhiqin Lu]{zlu@uci.edu}

 \author{Zuoqin Wang} \address{School of Mathematical Sciences, the University of Science and Technology of China, Hefei, Anhui Province, China} \email[Zuoqin Wang]{wangzuoq@ustc.edu.cn}



\begin{document}

\begin{abstract}
We extend White's quantization theorem to the regularized total
Gauss curvature of complete, connected, oriented surfaces immersed in $\R^n$
with $\mathbf H\in H^{-1}$ and a uniform local $L^s$ bound on the
second fundamental form for some $s>2$.  We then prove the quantum layer conjecture. If a complete, connected, noncompact, oriented
surface immersed in $\R^3$ is not totally geodesic and its second
fundamental form tends to zero at infinity, then its quantum layer
has a bound state at every strictly admissible width. There are
infinitely many bound states if the total Gauss curvature is
$-\infty$, or if it is finite and either positive or outside
White's lattice $4\pi\mathbb Z$.
\end{abstract}

\maketitle

\section{Introduction}
Let $\Sigma$ be a surface without boundary. 
Let $p:\Sigma\to\R^n$, $n\ge3$, be an oriented $\mathcal C^2$
immersion. Write $g=p^*\langle\cdot,\cdot\rangle$
for its induced metric, $N\Sigma$ for its normal bundle, $A$ for its
second fundamental form, and $\mathbf H=\operatorname{tr}_g A$ for
the mean-curvature vector. For $\nu\in N_x\Sigma$, the shape
operator $S_\nu$ is defined by
\[
 g(S_\nu X,Y)=\langle A(X,Y),\nu\rangle .
\]
The Gauss curvature $K$ satisfies $2K=|\mathbf H|^2-|A|^2$.
Write $K^+=\max\{K,0\}$ and $K^-=\max\{-K,0\}$, so that
$K=K^+-K^-$. We define the total Gauss curvature by
\[
 \mathcal K=\int_\Sigma K^+\,\dd V_g-\int_\Sigma K^-\,\dd V_g
\]
whenever at least one integral is finite.

\begin{backgroundtheorem}[{White's quantization theorem~\cite[Theorem~2]{White}}]
Let $\Sigma$ be a connected, oriented surface without boundary
immersed in $\R^n$ and complete in its induced metric $g$.
If $A\in L^2(\Sigma,g)$, then
\[
\mathcal K= \int_\Sigma K\,\dd V_g\in 2\pi\mathbb Z.
\]
If $n=3$, the integral belongs to $4\pi\mathbb Z$.
\end{backgroundtheorem}

On a connected complete noncompact surface the theorems of Cohn--Vossen and
Huber, as stated by Li and Tam~\cite[Proposition~1.1]{LiTam}, give
\[
 \int_\Sigma K^-\,\dd V_g<\infty
 \quad\Longrightarrow\quad
 \int_\Sigma K^+\,\dd V_g
 \le 2\pi\chi(\Sigma)+\int_\Sigma K^-\,\dd V_g<\infty .
\]
Thus $K\notin L^1$ implies $\int_\Sigma K^-\,\dd V_g=+\infty$.
We give a direct proof of the integrability implication for
$\mathcal C^2$ immersions in Section~\ref{sec:quantization}.

We call $\Lambda_n$ \emph{White's lattice} in dimension $n$, where
$\Lambda_3=4\pi\mathbb Z$ and $\Lambda_n=2\pi\mathbb Z$ for $n\ge4$.
We use the inhomogeneous Sobolev space
$H^1(\Sigma,g;\R^n)$ obtained by completing
$\mathcal C_c^\infty(\Sigma;\R^n)$ for the norm
\[
 \|j\|_{H^1(\Sigma,g;\R^n)}^2
 =\int_\Sigma (|j|^2+|Dj|_g^2)\,\dd V_g ,
\]
where $D$ denotes the derivative in the trivial Euclidean vector
bundle. The space $H^{-1}(\Sigma,g;\R^n)$ is its continuous dual.
Thus $\mathbf H\in H^{-1}(\Sigma,g;\R^n)$ means
\[
 \left|\int_\Sigma\langle\mathbf H,j\rangle\,\dd V_g\right|
 \le C\|j\|_{H^1(\Sigma,g;\R^n)}
 \quad\text{for all }j\in \mathcal C_c^\infty(\Sigma;\R^n).
\]

We define the \emph{regularized total Gauss curvature} by
$$
 \mathcal K_{\mathrm{reg}}
 =\int_\Sigma^{\mathrm{reg}} K\,\dd V_g
 :=\lim_{R\to\infty}\int_\Sigma
 K(x)\left(1-\frac{d_g(o,x)}{R}\right)_+^4\,\dd V_g(x)
$$
whenever the limit exists in the extended real line for every
$o\in\Sigma$ and is independent of $o$. If $\mathcal K$ is defined,
monotone convergence applied separately to $K^+$ and $K^-$ gives
$\mathcal K_{\mathrm{reg}}=\mathcal K$.

\begin{theorem}[Quantization of the regularized total Gauss curvature]
\label{thm:quantization}
Let $p:\Sigma\to\R^n$ be an oriented $\mathcal C^2$ immersion of a
connected noncompact surface without boundary. Assume that the induced
metric $g$ is complete, that $\mathbf H\in H^{-1}(\Sigma,g;\R^n)$,
and that for some $s>2$ and $r_0>0$,
\begin{equation}\label{eq:Alocal}
 \sup_{x\in\Sigma}\|A\|_{L^s(B_g(x,r_0),g)}<\infty .
\end{equation}
Then the limit defining $\mathcal K_{\mathrm{reg}}$ exists for every
$o\in\Sigma$ and is independent of the base point. Moreover,
$$
 \mathcal K_{\mathrm{reg}}=-\infty
 \qquad\text{or}\qquad
 \mathcal K_{\mathrm{reg}}\in\Lambda_n\cap(-\infty,0].
$$
In the second case, $\Sigma$ has finite topology and, for every
$o\in\Sigma$,
$$
 \lim_{R\to\infty}\frac{\operatorname{Area}_g(B_g(o,R))}{\pi R^2}
 =\chi(\Sigma)-\frac{\mathcal K_{\mathrm{reg}}}{2\pi}
 \in\{1,2,\ldots\}.
$$
In particular, if $K\in L^1(\Sigma,g)$, then
$\mathcal K=\mathcal K_{\mathrm{reg}}\in\Lambda_n\cap(-\infty,0]$.
\end{theorem}

The example at the end of Section~\ref{sec:quantization} has
$\mathcal K_{\mathrm{reg}}=0$ even though neither $K^+$ nor $K^-$
is integrable.

\pagebreak[3]
In integral geometry, estimates for total mean curvature often
require convexity or mean convexity. The following estimate for
the mean curvature pairing allows the mean curvature to change sign.

\begin{corollary}[Unbounded exterior pairing]\label{thm:dual}
Let $(\Sigma,g)$ be connected, complete, and noncompact.
Assume that $K^-\in L^1(\Sigma,g)$ and that $A$ satisfies
\eqref{eq:Alocal} for some $s>2$ and $r_0>0$. If $\mathcal K>0$ or
$\mathcal K\notin\Lambda_n$, then for every compact $C\subset\Sigma$,
\begin{equation}\label{eq:dual}
 \sup_{0\ne j\in C_c^\infty(\Sigma\setminus C;\R^n)}
 \frac{\bigl|\int_\Sigma\langle\mathbf H,j\rangle\,\dd V_g\bigr|}
      {\|j\|_{H^1(\Sigma,g;\R^n)}}=\infty .
\end{equation}
\end{corollary}

Condition~\eqref{eq:Alocal} holds if $A\in L^s(\Sigma,g)$ for
some $s>2$. It also holds when $A$ is bounded, by the small-ball
area bound from Lemma~\ref{lem:graphs}. Within this class,
Theorem~\ref{thm:quantization} extends White's quantization theorem to
surfaces with $K\in L^1$ and $\mathbf H\in H^{-1}$. Indeed,
$2|K|\le |A|^2$ and $|\mathbf H|^2\le 2|A|^2$ imply that White's
hypothesis gives $K\in L^1$ and $\mathbf H\in L^2\subset H^{-1}$.

On a noncompact surface we use the resolvent of the
Laplace--Beltrami operator to deform $p$ to a smooth immersion
$q$ with $K_q^+\in L^1$. Comparing the two Gauss maps identifies
$\mathcal K_{\mathrm{reg}}$ with the total Gauss curvature of $q$.
If this value is finite, then $A_q\in L^2$ and White's theorem
applies to $q$. Since $g$ and $g_q$ are asymptotically equivalent,
the Hartman--Shiohama area formula for $q$ gives the area ratio
for $g$ in terms of $\mathcal K_{\mathrm{reg}}$.

\vspace{.2in}

Let $k=n-2$. At each $x\in\Sigma$, the normal space
$N_x\Sigma=dp_x(T_x\Sigma)^\perp$ is a $k$-dimensional Euclidean
space. For a radius $a>0$, the open disk of normal vectors of
length less than $a$ at each point gives the disk bundle and
normal map
\[
 \Omega_a=\{(x,\nu):x\in\Sigma,\ \nu\in N_x\Sigma,\ |\nu|<a\},
 \qquad F(x,\nu)=p(x)+\nu .
\]
Set
\[
 \kappa_\infty
 =\sup_{\substack{x\in\Sigma,\ \omega\in N_x\Sigma\\|\omega|=1}}
    \|S_\omega\|_{\mathrm{op}} .
\]
We call $a>0$ \emph{strictly admissible} if $a\kappa_\infty<1$.
The normal connection determines a horizontal lift $X^h$
of each $X\in T_x\Sigma$ by parallel transport of $\nu$.
Then $dF(X^h)=dp((I-S_\nu)X)$, while $dF$ is the identity on
vertical vectors in the normal fiber. For strictly admissible $a$,
we have $\|S_\nu\|_{\mathrm{op}}\le a\kappa_\infty<1$ throughout
$\Omega_a$, so $dF$ is invertible. The
\emph{intrinsic quantum tube} of radius $a$ is $\Omega_a$ with the
pullback metric $G=F^*\langle\cdot,\cdot\rangle$ and Dirichlet
conditions on the fiber boundary $|\nu|=a$. When $F$ is injective,
this is the Euclidean domain swept out by the open normal disks
$p(x)+B_a(N_x\Sigma)$, equipped with the Dirichlet Laplacian.

A \emph{quantum layer} is the codimension-one case of this construction.
The global unit normal $N$ identifies $\nu=tN(x)$ with
$t\in(-a,a)$, so that
\[
 \Omega_a=\Sigma\times(-a,a),\qquad F(x,t)=p(x)+tN(x).
\]
The two Dirichlet faces $t=\pm a$ map to the parallel surfaces
$p(x)\pm aN(x)$. The transverse interval has width $2a$.

For either construction, let $\Delta_a$ be the nonnegative self-adjoint
Dirichlet Laplacian in $L^2(\Omega_a,\dd V_G)$ associated with the
quadratic form
\[
 q_a[u]=\int_{\Omega_a}|\nabla_G u|_G^2\,\dd V_G,\qquad
 u\in H_0^1(\Omega_a,G).
\]

\noindent\textbf{Spectral notation.}
Write $\mathcal H=L^2(\Omega_a,\dd V_G)$. The spectrum of $\Delta_a$ is
\[
 \sigma(\Delta_a)
 =\{\lambda\in\R : \Delta_a-\lambda I
     \text{ has no bounded inverse on }\mathcal H\}.
\]
Its discrete spectrum $\sigma_{\disc}(\Delta_a)$ consists of the
isolated eigenvalues of finite multiplicity. The essential spectrum is
\[
 \sigma_{\ess}(\Delta_a)
 =\sigma(\Delta_a)\setminus\sigma_{\disc}(\Delta_a).
\]
We call $\inf\sigma_{\ess}(\Delta_a)$ the \emph{threshold of the
essential spectrum}. A \emph{bound state} is an $L^2$ eigenfunction
of $\Delta_a$ whose eigenvalue lies strictly below this threshold.

Let $B_a^k$ be the Euclidean ball of radius $a$ in $\R^k$.
For a quantum tube or layer, the first transverse Dirichlet
eigenvalue is
\[
\lambda_1=\lambda_1(B_a^k)=a^{-2}\lambda_1(B_1^k).
\]
In particular, for a quantum layer, $\lambda_1=\pi^2/(4a^2)$.

\vspace{.1in}

Motivated by models in mesoscopic physics, Duclos, Exner, and
Krej\v{c}i\v{r}\'ik~\cite{DEK} proved the following result.

\begin{backgroundtheorem}[Part of Theorem~2.1 of~\cite{DEK}]
Suppose that $p$ is an embedding into $\R^3$ and that $(\Sigma,g)$ is complete,
noncompact, and simply connected, with a pole. Assume that
$A\not\equiv0$, that $|A|\to0$ at infinity, that
$\int_\Sigma |K|\,\dd V_g<\infty$, and that $\mathcal K\le0$.
If $a>0$ satisfies $a\kappa_\infty<1$ and the normal map of the
layer is injective, then $\Delta_a$ has a ground state with
eigenvalue $0<\lambda_0<\lambda_1$.
\end{backgroundtheorem}

Carron, Exner, and Krej\v{c}i\v{r}\'ik~\cite[Theorem~1 and Corollary~1]{CEK}
extended this bound-state result to layers over surfaces without a pole,
including surfaces with handles or multiple ends.

Recall that a complete noncompact manifold is \emph{parabolic} if
every compact set admits compactly supported cutoffs equal to one
near the set with arbitrarily small Dirichlet
integral~\cite[Section~4, Proposition~1]{LLTubes}.
Lin and Lu~\cite[Theorem~3 and Corollary~1]{LLTubes} considered
quantum tubes over complete, noncompact, oriented parabolic
submanifolds with $A\not\equiv0$ and $|A|\to0$ at infinity.
Under their radius bound, they proved that a bound state exists
if a weighted sum of curvature invariants is integrable and has
nonpositive integral. For surfaces, this amounts to
$K\in L^1(\Sigma,g)$ and $\mathcal K\le0$.
Krej\v{c}i\v{r}\'ik and Lu studied the essential spectrum of immersed layers in
arbitrary dimension and codimension, allowing cross-sections
more general than balls. They proved that the essential spectrum
is the half-line starting at the first transverse Dirichlet
eigenvalue when the second fundamental form vanishes at infinity
and cross-section transport is asymptotically parallel in their
sense~\cite[Theorem~3]{KL}. For round-disk tubes, we use Lin and Lu's
lower-bound argument~\cite[Theorem~1]{LLTubes} and the quadratic-form
comparison of Krej\v{c}i\v{r}\'ik and Lu~\cite[Theorem~2]{KL}.
For the thin-layer limit of the magnetic Dirichlet Laplacian
around hypersurfaces, see Krej\v{c}i\v{r}\'ik, Raymond, and Tu\v{s}ek~\cite{KRT}.

In codimension one, Lin and Lu~\cite[Conjecture~1]{LinLu}
conjectured that the sign condition on the total Gauss
curvature can be removed. Lu and Rowlett~\cite[Conjecture~2]{LR}
later formulated a version of this conjecture for sufficiently
small widths, with the threshold depending only on the supremum
of the norm of the second fundamental form. In this paper, 
we prove the conjecture in every codimension and for every
strictly admissible radius, without assuming that $K$ is integrable.

\begin{theorem}\label{thm:main}
Suppose that $(\Sigma,g)$ is connected, complete and noncompact,
that $A\not\equiv 0$ and that $A$ is bounded. Then for every $a>0$ with
$a\kappa_\infty<1$,
\[
\inf  \sigma(\Delta_a)<\lambda_1.
\]
If $\inf\sigma_{\ess}(\Delta_a)=\lambda_1$, then $\Delta_a$ has
at least one bound state. Under the same spectral hypothesis,
there are infinitely many eigenvalues below $\lambda_1$, counted
with multiplicity, in either of the following cases.
\begin{itemize}
\item[(i)] $K^+\in L^1(\Sigma,g)$ and
$\displaystyle\int_\Sigma K^-\,\dd V_g=+\infty$.
\item[(ii)] $K^-\in L^1(\Sigma,g)$ and either $\mathcal K>0$
or $\mathcal K\notin\Lambda_n$.
\end{itemize}
\end{theorem}

The following corollary proves the quantum layer conjecture as formulated
by Lin and Lu~\cite[Conjecture~1]{LinLu} and by Lu and
Rowlett~\cite[Conjecture~2]{LR}.

\begin{corollary}[Quantum layer conjecture]
\label{cor:quantum-layer}
Let $\Sigma$ be a connected, complete, oriented noncompact surface
immersed in $\R^3$. Assume that $A\not\equiv0$ and that $|A|\to0$ at
infinity. For every $a>0$ with
$a\kappa_\infty<1$, the quantum layer of width $2a$ has a bound state
with eigenvalue below $\pi^2/(4a^2)$.
\end{corollary}

We prove Corollary~\ref{cor:quantum-layer} in
Section~\ref{sec:essential}, where we show that $|A|\to0$ at infinity
implies $\inf\sigma_{\ess}(\Delta_a)=\lambda_1$.

The proof of Theorem~\ref{thm:main} uses weak parabolicity for
$2\Delta_g+K$. Even on a nonparabolic base, one can choose cutoffs
equal to one near any compact set with form value at most
$2\pi+\varepsilon$ (Proposition~\ref{prop:weak-parabolicity}).

The thin-layer limit helps explain the quantum layer conjecture.
Under the hypotheses of~\cite[Section~7.1.1]{KRT}, in the absence
of a magnetic field, the effective operator for
$\Delta_a-\pi^2/(4a^2)$ as $a\to0$ is the Schr\"odinger operator
$\Delta_g+V$ on $\Sigma$, where
\[
 V=K-\frac14|\mathbf H|^2=-\frac14(k_1-k_2)^2\le0,
\]
and $k_1,k_2$ are the principal curvatures. This attractive potential suggests
the existence of bound states in sufficiently thin layers.
Corollary~\ref{cor:quantum-layer} establishes the existence of a bound
state for every strictly admissible width. In particular, the same range of widths
$0<2a<2/M$ works for all surfaces satisfying the hypotheses of the
corollary with $\kappa_\infty\le M$, where $M>0$.

\medskip
\noindent\textbf{Acknowledgment.}
The authors thank David Krej\v{c}i\v{r}\'ik for his interest in this work
and for his helpful comments. In particular, he pointed out that in
Theorem~\ref{thm:main} it suffices to assume that the second fundamental
form is bounded. An earlier version of the paper assumed that it
tends to zero at infinity.

\subsection{AI Disclosure}
In preparing this article, the authors used generative AI tools,
including \mbox{ChatGPT}. They independently verified the mathematical
content and take full responsibility for it.

\section{Quantization of the total Gauss curvature}
\label{sec:quantization}

On the base surface we use $\Delta_g=-\operatorname{div}_g\nabla_g$.
In a graph chart, $D_t$ denotes the Euclidean disk of radius $t$
centered at the origin.

The following two lemmas are local versions of standard
graphical representation results for immersed submanifolds
(cf.~\cite[Theorem~2.6]{Breuning}). We include their proofs
for completeness.

\begin{lemma}[Local graphs]\label{lem:graphs}
Suppose that $(\Sigma,g)$ is complete and that $|A|\le M$
on the intrinsic ball $B_g(x,4r)$, where $4rM\le 1/4$.  There is a graph chart over a disk of radius $r$ in
the affine tangent plane $p(x)+dp(T_x\Sigma)$ whose image
contains $B_g(x,r)$ and lies in $B_g(x,2r)$.
The graph has slope bounded by $CrM$ and second derivatives bounded
by $CM$.
\end{lemma}

\begin{proof}
The ambient orthogonal projection onto the moving tangent plane
has derivative of operator norm at most $|A|$. Along any path of
length at most $4r$ from $x$, the tangent projections thus differ
by at most $4rM$. Orthogonal projection of the immersion onto the
tangent plane at $x$ therefore has invertible differential with
inverse norm at most $2$ on $B_g(x,4r)$. Lift the straight segment
from the origin to each point of the planar disk, starting at $x$.
Each lift has length at most $2r$, and completeness extends it to
the endpoint. By continuous dependence on the endpoint, the lifted
endpoints define a continuous section of the projection. Locally,
this section agrees with the $\mathcal C^2$ inverse of the projection
and hence defines a $\mathcal C^2$ graph chart. Any path from $x$ of length less than $r$ projects
into $D_r$. Uniqueness of lifts shows that the path lies in the chart,
which therefore contains $B_g(x,r)$. The tangent-plane bound
gives the slope estimate, and the second fundamental form of the
vector-valued graph gives the second derivative estimate.
\end{proof}

\begin{lemma}[Graph charts under a local $L^s$ bound on $A$]
\label{lem:lpgraphs}
Suppose that the immersion is complete, and that
$\|A\|_{L^s(B_g(x,r_0),g)}\le M$ for some $x\in\Sigma$,
$s>2$, and $r_0>0$. There is a radius $r>0$, depending only on
$s$, $r_0$, and $M$, such that $x$ has a graph chart $U_x$
over $D_r$ in its tangent plane. The graph function $f_x:D_r\to\R^{n-2}$
has $Df_x(0)=0$ and $\|Df_x\|_{\mathrm{op}}\le 1$, and
$\|D^2 f_x\|_{L^s(D_r)}$ is uniformly bounded. Moreover,
$B_g(x,r)\subset U_x\subset B_g(x,\sqrt 2 r)$ and, for $0<t\le r$,
\begin{equation}\label{eq:smallballs}
 \frac{\pi}{2}t^2\le \operatorname{Area}_g(B_g(x,t))
 \le 2\pi t^2 .
\end{equation}
\end{lemma}

\begin{proof}
Choose $r$ with $\sqrt 2 r<r_0$ and $C_s M r^{1-2/s}<1/2$,
where $C_s$ is the constant in the estimates below. The tangent-plane projection
gives a local graph through $x$. For any such graph over $D_t$,
$t\le r$, with slope at most one, lifting radial segments shows
that the graph lies in $B_g(x,\sqrt 2 t)$. The graph formula and
Morrey's inequality give~\cite[Lemmas~2.2 and 2.4]{Breuning}
\[
 \|D^2f_x\|_{L^s(D_t)}\le C M,\qquad
\sup_{D_t}\|Df_x\|_{\mathrm{op}}
 \le C_s M t^{1-2/s}<\tfrac12 .
\]

The graph branches through $x$ agree on overlapping disks
by local inverse uniqueness. If the maximal radius of continuation
with slope at most one were $t<r$, the graph section would extend
to $\overline{D_t}$ because it is $\sqrt 2$-Lipschitz for the
intrinsic distance and the metric is complete. At each point of
its extended image the tangent projection is still a local
diffeomorphism by the slope bound. The projection is injective
on the compact image of the extended section and is therefore
injective on some neighborhood of this image. Indeed, otherwise
one could take pairs with equal projections in shrinking
neighborhoods of the image. A convergent subsequence would yield
the same limit for both points, contradicting local invertibility.
The inverse extends the graph to a larger disk with slope less
than one. This proves existence on $D_r$.

As in Lemma~\ref{lem:graphs}, paths of length less than $t$ show
that the graph over $D_t$ contains $B_g(x,t)$. The graph over
$D_{t/\sqrt{2}}$ lies in $B_g(x,t)$ by the slope bound. Its area
density over the disk is between one and two, which gives
\eqref{eq:smallballs}.
\end{proof}

\begin{lemma}[Finite energy and total Gauss curvature]
\label{lem:finite-energy}
A smooth, complete, noncompact, connected, oriented surface in
$\R^n$ with $A\in L^2$ satisfies $\mathcal K\in\Lambda_n$ and
$\mathcal K\le0$.
\end{lemma}

\begin{proof}
White's theorem gives $\mathcal K\in\Lambda_n$. The Michael--Simon
inequality~\cite{MS} for compactly supported functions on a
surface is
\[
 \|u\|_2\le C\left(\|du\|_1+\int_\Sigma|\mathbf H||u|\,\dd V_g\right).
\]
Since $\mathbf H\in L^2$, its norm outside a sufficiently
large compact set is less than $1/(2C)$. Absorption gives
$\|u\|_2\le 2C\|du\|_1$ for functions supported there. For a
ball $B_g(x,t)$ outside that compact set, apply this inequality
to Lipschitz cutoffs converging to its indicator. Coarea gives
$V_x(t)^{1/2}\le 2C V_x'(t)$ for almost every such $t$, where
$V_x(t)=\operatorname{Area}_g(B_g(x,t))$. Integration from zero
gives $V_x(t)\ge c t^2$. For large $R$, choose a point at
distance $R/2$ from a fixed point $x_0$ and apply the bound to
its ball of radius $R/4$. This ball lies outside the compact
set and inside $B_g(x_0,R)$. Hence the area ratio of $B_g(x_0,R)$
is bounded below by a positive constant.

For a complete noncompact surface with integrable Gauss curvature,
Shiohama's extension~\cite{Shiohama} of Hartman's formula~\cite{Hartman}
and the finite-topology theorem imply~\cite[Propositions~1.1 and~1.2]{LiTam}
\begin{equation}\label{eq:areagrowth}
 \lim_{R\to\infty}\frac{\operatorname{Area}_g(B_g(x_0,R))}{\pi R^2}
 =\chi(\Sigma)-\frac{\mathcal K}{2\pi},
 \qquad \chi(\Sigma)\le1.
\end{equation}
The positive area ratio gives $\mathcal K<2\pi$. Since both
quantization lattices are contained in $2\pi\mathbb Z$, this
implies $\mathcal K\le0$. See also~\cite[Section~3]{LinLu} for the
area-growth and quantization formulas in the study of quantum layers.
\end{proof}

\begin{remark}
When $n=3$, Lemma~\ref{lem:finite-energy} has a simpler proof
that avoids the Michael--Simon inequality. Indeed, the area ratio
in~\eqref{eq:areagrowth} is nonnegative, so
$\mathcal K\le 2\pi\chi(\Sigma)\le 2\pi$.
Since White's theorem gives $\mathcal K\in 4\pi\mathbb Z$,
we conclude that $\mathcal K\le 0$.
\end{remark}

\medskip
\noindent\textbf{Radial cutoffs.}
Fix $o\in\Sigma$ and set $v_R(x)=(1-d_g(o,x)/R)_+$ and
$u_R=v_R^2$. For connected, complete, noncompact, orientable $\Sigma$,
\begin{equation}\label{eq:radial}
 \int_\Sigma K u_R^2\,\dd V_g+3\|\nabla u_R\|_2^2\le 2\pi,
 \qquad
 \|\nabla u_R\|_2^2=\frac4{R^2}\int_\Sigma v_R^2\,\dd V_g .
\end{equation}
Indeed, apply B\'erard and Castillon~\cite[Lemma~2.3, (2.12)]{BC}
with $\xi(t)=(1-t/R)^2$ on $[0,R]$, using
$(\xi^2)''=3(\xi')^2$ and $|\nabla d_g(o,\cdot)|=1$ almost everywhere.
For a $\mathcal C^2$ immersion the estimate follows by smooth
approximation in $\mathcal C^2$ on compact sets with
$(1-\varepsilon_i)g\le g_i\le(1+\varepsilon_i)g$ globally,
$\varepsilon_i\downarrow0$. Such complete approximations are
obtained by mollifying the terms of a locally finite partition
of unity with summably small $\mathcal C^2$ errors in charts
and first derivative errors in the $g$-norm. For fixed $R$ the supports lie in a common compact set,
where distances from $o$ and curvature densities converge uniformly.
The second identity in~\eqref{eq:radial} gives convergence of the energies.

In particular,
\[
 \int_\Sigma K^+u_R^2\,\dd V_g
 \le 2\pi+\int_\Sigma K^-u_R^2\,\dd V_g.
\]
If $K^-\in L^1$, monotone convergence as $R\to\infty$ gives
$K^+\in L^1$. This proves the integrability assertion used
above at the regularity of our immersion.

\begin{lemma}[Comparison of the two immersions]\label{lem:comparison}
Suppose that $(\Sigma,g)$ is connected, complete and noncompact,
that $\mathbf H\in H^{-1}$ and that~\eqref{eq:Alocal} holds.
For each $o\in\Sigma$, let $u_R$ be the radial cutoff
defined immediately before~\eqref{eq:radial}.
Then there exists a smooth complete immersion
$q:\Sigma\to\R^n$ with $K_q^+\in L^1(g_q)$ such that, for every $o$,
\[
 \lim_{R\to\infty}\int_\Sigma K u_R^2\,\dd V_g
 =\int_\Sigma K_q\,\dd V_{g_q}.
\]
If $\int_\Sigma K_q^-\,\dd V_{g_q}=+\infty$, the limit is $-\infty$.
Otherwise $A_q\in L^2(g_q)$, the limit belongs to
$\Lambda_n\cap(-\infty,0]$, and $\Sigma$ has finite topology.
In the latter case the area ratios for $g$ and $g_q$ have the
same positive limit.
\end{lemma}

\begin{proof}
Since $\Delta_g p=-\mathbf H\in H^{-1}(\Sigma,g;\R^n)$, the Riesz
representation theorem gives a unique weak solution
$w\in H^1(\Sigma,g;\R^n)$ of
$$
 (1+\Delta_g)w=\Delta_g p.
$$
Interior regularity gives $w\in W^{2,2}_{\mathrm{loc}}$ since $g$
is $\mathcal C^1$ and $\mathbf H$ is locally bounded.

By~\eqref{eq:Alocal} and Lemma~\ref{lem:lpgraphs}, there is a graph
chart $U_x$ of fixed radius $r$ centered at each $x\in\Sigma$. In these
charts Morrey's inequality gives a uniform $\mathcal C^{1,\alpha}$
bound for $p-p(x)$, where $\alpha=1-2/s$. Thus $g$ is uniformly
elliptic with a uniform $\mathcal C^{0,\alpha}$ bound.
The key observation is that $h_x=p-p(x)-w$ satisfies
$$
 (1+\Delta_g)h_x=p-p(x).
$$
Let $U'_x$ be the concentric chart of radius $r/2$. Applying local
boundedness and the divergence-form Schauder estimates componentwise
\cite[Theorem~8.17 and Corollary~8.36]{GT}, we obtain
$$
 \|h_x\|_{\mathcal C^{1,\alpha}(U'_x)}
 \le C\bigl(\|h_x\|_{L^2(U_x)}+\|p-p(x)\|_{L^\infty(U_x)}\bigr).
$$
The right-hand side is uniformly bounded since $w\in L^2(\Sigma,g)$
and the charts have uniformly bounded area. Thus $w=p-p(x)-h_x$
has a uniform $\mathcal C^{1,\alpha}$ bound on $U'_x$.

Each $U'_x$ contains $B_g(x,r/2)$, and orthogonal projection
onto the tangent plane is $1$-Lipschitz. Thus $|w|+|dw|_g$ is
uniformly H\"older continuous on these balls. If it failed to tend
to zero at infinity, it would be bounded below by a positive constant
on infinitely many disjoint balls of a fixed small radius. By the
area lower bound in~\eqref{eq:smallballs}, this would contradict
$w\in H^1(\Sigma,g;\R^n)$. Hence
\begin{equation}\label{eq:smallw}
 |w|+|dw|_g\longrightarrow0
 \qquad\text{as }x\to\infty .
\end{equation}

Let $\theta$ be a smooth distance cutoff equal to zero on a
large ball and one outside a larger ball. Its gradient can be bounded independently of the radius
by smoothing distance cutoffs. For the inner radius sufficiently
large, \eqref{eq:smallw} gives $|d(\theta w)|_g<1/2$ on $\Sigma$. Define
\[
 q=p-\theta w,\qquad g_q=q^*\langle\cdot,\cdot\rangle.
\]
Since $dp$ is isometric with respect to $g$, $q$ is an immersion,
$g_q$ and $g$ are uniformly equivalent, and
$g_q(X,X)\to1$ uniformly over $g$-unit tangent vectors $X$
as their base points go to infinity. In particular $g_q$ is complete.
Outside a compact set, $\theta=1$ and $\Delta_g q=w$.
Thus $\Delta_g q\in L^2(\Sigma,g;\R^n)$ and $|dq|_g$ is bounded.

Since $w\in H^1$, we also have $dq-dp\in L^2(g)$. We may replace
$q$ by a smooth immersion, still denoted by $q$, retaining
$\Delta_g q\in L^2(g)$, $dq-dp\in L^2(g)$,
$\sup_\Sigma |dq-dp|_g<1/2$ and $|dq-dp|_g\to0$ at infinity.
Indeed, mollify the terms of a locally finite partition of unity
for $q\in\mathcal C^1\cap W^{2,2}_{\mathrm{loc}}$ in relatively compact
charts, keeping the supports in the charts and the sums of the
$\mathcal C^1$ and $W^{2,2}$ errors arbitrarily small in $g$. The derivative errors then vanish
at infinity and the Laplacian error belongs to $L^2(g)$.

The normal projection of $-\Delta_g q$ for $q$ is
$\operatorname{tr}_g A_q$. Since
$|g_q^{-1}-g^{-1}|_g\le C|dq-dp|_g$, comparing traces gives
\[
 |\mathbf H_q|\le|\Delta_g q|+C|dq-dp|_g\,|A_q|_{g_q}.
\]
Since $|dq-dp|_g\to0$, choose a compact set $E\subset\Sigma$ such
that $C|dq-dp|_g\le\tfrac12$ on $\Sigma\setminus E$. There we have
$$
 |\mathbf H_q|^2\le 2|\Delta_g q|^2+\tfrac12|A_q|_{g_q}^2.
$$
With the convention $\mathbf H_q=\operatorname{tr}_{g_q}A_q
=-\Delta_{g_q}q$, the Gauss equation for $q$ now gives
$$
 K_q=\tfrac12\bigl(|\mathbf H_q|^2-|A_q|_{g_q}^2\bigr)
 \le |\Delta_g q|^2-\tfrac14|A_q|_{g_q}^2
 \quad\text{on }\Sigma\setminus E.
$$
Set $f=|\Delta_g q|^2$ on $\Sigma\setminus E$ and
$f=\tfrac12|\mathbf H_q|^2$ on $E$. Since $\Delta_g q\in L^2(g)$,
$g_q$ and $g$ are uniformly equivalent, and $q$ is smooth,
$f$ is nonnegative and belongs to $L^1(g_q)$. The Gauss equation
on $E$ gives $K_q=f-\tfrac12|A_q|_{g_q}^2$ there. Thus on all of
$\Sigma$,
$$
 K_q\le f-\tfrac14|A_q|_{g_q}^2.
$$
In particular,
\[
 K_q^+\le f,\qquad |A_q|_{g_q}^2\le 4(f+K_q^-).
\]
Thus $K_q^+\in L^1(g_q)$ even if $\int_\Sigma K^+\,\dd V_g$
and $\int_\Sigma K^-\,\dd V_g$ are both infinite.

Comparing the oriented tangent Gauss maps gives a one-form
$\eta$ satisfying
\begin{equation}\label{eq:trans}
 \begin{aligned}
 K_q\,\dd V_{g_q}-K\,\dd V_g&=d\eta,\\
 |\eta|_g&\le C|dq-dp|_g\bigl(|A|_g+|A_q|_{g_q}\bigr).
 \end{aligned}
\end{equation}
The distance between the oriented tangent planes is at most
$C|dq-dp|_g$ by smooth dependence on the spanning frame near
orthonormal pairs. The bound $1/2$ above can be made arbitrarily
small. At each point let $\Gamma_t$, $0\le t\le1$, be the short
geodesic from the oriented tangent plane of $p$ to that of $q$.
It depends smoothly on its endpoints near the diagonal of the
compact oriented Grassmannian. Since
the differential of each Gauss map is its second fundamental form,
$|\partial_t\Gamma_t|\le C|dq-dp|_g$ and
$|d\Gamma_t|_g\le C(|A|_g+|A_q|_{g_q})$.
Let $\omega$ be the curvature form of the oriented tautological
plane bundle with its projected connection, with sign chosen so
that its pullback by a tangent Gauss map is Gauss curvature times
area. This follows since the induced connection is Levi-Civita.
Locally $\omega$ is the differential of a connection one-form,
so it is closed. Thus the homotopy formula gives~\eqref{eq:trans}
with
\[
 \eta(X)=\int_0^1\omega_{\Gamma_t}(\partial_t\Gamma_t,d\Gamma_t X)\,\dd t .
\]
For $p$ of class $\mathcal C^2$ this holds distributionally by local
smooth approximation in $\mathcal C^2$, and hence also against
compactly supported Lipschitz tests by density.

Fix $o\in\Sigma$. We have
\[
 \int_\Sigma v_R^6|A|^2\,\dd V_g
 \le C\left(1+\int_\Sigma v_R^2\,\dd V_g\right).
\]
Indeed, choose $h>0$ small so that the $h$-balls have area bounded
below and the integrals of $|A|^2$ over $3h$-balls are uniformly
bounded, by~\eqref{eq:Alocal} and~\eqref{eq:smallballs}. For
$d_g(o,x)\ge2h$, move $2h$ towards $o$ on a minimizing path. On the
$h$-ball about the resulting point, $v_R\ge v_R(x)$. Thus
$v_R(x)^6\le C\int_{B_g(x,3h)}v_R^2\,\dd V_g$. Multiply by
$|A(x)|^2$ and use Fubini, treating $B_g(o,2h)$ separately.

Set
\[
 E_R=\|\nabla u_R\|_2^2,\qquad
 N_R=\int_\Sigma u_R^2 K_q^-\,\dd V_{g_q},\qquad
 M_R=(1+E_R+N_R)^{1/2}.
\]
Testing~\eqref{eq:trans} with $u_R^2=v_R^4$ gives
\begin{equation}\label{eq:compare}
 \int_\Sigma K u_R^2\,\dd V_g
 =\int_\Sigma K_q^+ u_R^2\,\dd V_{g_q}-N_R+o(M_R).
\end{equation}
Indeed, $|d(v_R^4)|_g\le4v_R^3/R$, and the preceding bounds give
\[
 \frac1{R^2}\int_\Sigma v_R^6
 \bigl(|A|_g^2+|A_q|_{g_q}^2\bigr)\,\dd V_g
 \le C\left(E_R+\frac{1+N_R}{R^2}\right).
\]
Here we used $v_R^6\le u_R^2$ for the term involving $A_q$ and
the uniform equivalence of the metrics. Consequently
$v_R^3(|A|_g+|A_q|_{g_q})/(R M_R)$ is bounded in $L^2(g)$ and
converges locally uniformly to zero. It therefore converges
weakly to zero in $L^2(g)$. Pairing with $|dq-dp|_g\in L^2(g)$
proves~\eqref{eq:compare}.

Combining~\eqref{eq:radial} and~\eqref{eq:compare} yields
\[
 3E_R\le 2\pi+N_R+o(M_R).
\]
Since $M_R^2=1+E_R+N_R$, absorbing the error gives
$M_R^2\le C(1+N_R)$ for large $R$.
If $\int_\Sigma K_q^-\,\dd V_{g_q}=+\infty$, then $N_R\uparrow+\infty$.
The positive term in~\eqref{eq:compare} is bounded by $\int_\Sigma f\,\dd V_{g_q}$,
and the error is $o(\sqrt{N_R})$. Hence the left-hand side tends
to $-\infty$.

If $K_q^-\in L^1(g_q)$, then $M_R$ is bounded and $K_q\in L^1(g_q)$.
Dominated convergence in~\eqref{eq:compare} proves the desired identity.
Moreover, $|A_q|_{g_q}^2\le 4(f+K_q^-)$ gives $A_q\in L^2(g_q)$.
Lemma~\ref{lem:finite-energy} now gives
$\int_\Sigma K_q\,\dd V_{g_q}\in\Lambda_n\cap(-\infty,0]$.

For any $x_0\in\Sigma$ and each $0<\varepsilon<1$, asymptotic metric equivalence gives
$(1-\varepsilon)d_g(x_0,x)-C_\varepsilon\le d_{g_q}(x_0,x)
\le(1+\varepsilon)d_g(x_0,x)+C_\varepsilon$. This follows by
comparing a minimizing path for each metric from its last exit
from a fixed compact set. In particular, for large $R$,
\[
 B_g\!\left(x_0,\frac{R-C_\varepsilon}{1+\varepsilon}\right)
 \subset B_{g_q}(x_0,R)
 \subset B_g\!\left(x_0,\frac{R+C_\varepsilon}{1-\varepsilon}\right).
\]
Outside a compact set the ratio of the volume densities is arbitrarily
close to one. Dividing the resulting area bounds by $\pi R^2$ and
letting first $R\to\infty$ and then $\varepsilon\downarrow0$ shows
that the two area-growth ratios agree. By~\eqref{eq:areagrowth} applied to $q$,
$\Sigma$ has finite topology and the common ratio is
$\chi(\Sigma)-\frac1{2\pi}\int_\Sigma K_q\,\dd V_{g_q}$.
It is a positive integer by the proof of Lemma~\ref{lem:finite-energy}.

\end{proof}

\begin{proof}[Proof of Theorem~\ref{thm:quantization}]
Let $q$ be the immersion given by Lemma~\ref{lem:comparison}.
For every $o\in\Sigma$ we have
$$
 \lim_{R\to\infty}\int_\Sigma
 K(x)\left(1-\frac{d_g(o,x)}{R}\right)_+^4\,\dd V_g(x)
 =\int_\Sigma K_q\,\dd V_{g_q}.
$$
Since $K_q^+\in L^1(g_q)$, the right-hand side is well defined.
The same $q$ works for every $o$, so the limit is independent of
the base point. In particular, $\mathcal K_{\mathrm{reg}}=-\infty$
if $K_q^-\notin L^1(g_q)$.

Suppose now that $K_q\in L^1(g_q)$. By Lemma~\ref{lem:comparison},
$A_q\in L^2(g_q)$, $\Sigma$ has finite topology, and the metrics
$g$ and $g_q$ have the same positive limiting area ratio.
Lemma~\ref{lem:finite-energy} gives
$\mathcal K_{\mathrm{reg}}\in\Lambda_n\cap(-\infty,0]$.
Applying~\eqref{eq:areagrowth} to $q$, we obtain
$$
 \lim_{R\to\infty}\frac{\operatorname{Area}_g(B_g(o,R))}{\pi R^2}
 =\chi(\Sigma)-\frac{1}{2\pi}\int_\Sigma K_q\,\dd V_{g_q}
 =\chi(\Sigma)-\frac{\mathcal K_{\mathrm{reg}}}{2\pi}.
$$
The ratio is an integer since $\Lambda_n\subset 2\pi\mathbb Z$.
Finally, if $K\in L^1(\Sigma,g)$, dominated convergence in the
first display gives $\mathcal K_{\mathrm{reg}}=\mathcal K\in\R$.
\end{proof}

\begin{proof}[Proof of Corollary~\ref{thm:dual}]
Suppose the supremum is finite for some compact set $C$. Choose
$\theta\in C_c^\infty(\Sigma)$ equal to one near $C$. Pairing
$\mathbf H$ with $\theta j$ is bounded in the $L^2$ norm of $j$
since $\theta\mathbf H$ is square-integrable. Pairing with
$(1-\theta)j$ is bounded in the $H^1$ norm of $j$ by the exterior
bound and the product rule. Thus $\mathbf H\in H^{-1}(\Sigma,g;\R^n)$.
By~\eqref{eq:radial}, $K^-\in L^1$ implies $K\in L^1$.
Theorem~\ref{thm:quantization} now gives
$\mathcal K=\mathcal K_{\mathrm{reg}}\in\Lambda_n\cap(-\infty,0]$,
a contradiction.
\end{proof}

\begin{remark}[Area growth of the ends]
Under the hypotheses of Theorem~\ref{thm:quantization}, suppose that
$\mathcal K_{\mathrm{reg}}$ is finite and let $E_1,\ldots,E_m$ be the ends
of $\Sigma$. Following Li and Tam~\cite[Section~4, p.~154]{LiTam},
extend $g_q$ on each end across a disk to a complete conformal
metric on $\mathbb C$ with curvature $K_i$ and area element $\dd A_i$.
Since $K_q\in L^1(g_q)$ and the disk is compact,
$K_i\in L^1(\mathbb C,\dd A_i)$. For the original metric $g$,
even $K^+$ can fail to be integrable, as the next remark shows.
Set $\alpha_i=(2\pi)^{-1}\int_{\mathbb C}K_i\,\dd A_i$.
Intersecting the ball inclusions in the proof of
Lemma~\ref{lem:comparison} with $E_i$ and using
$\dd V_{g_q}/\dd V_g\to1$ at infinity gives
$$
 \lim_{R\to\infty}
 \frac{\operatorname{Area}_g(B_g(o,R)\cap E_i)}{\pi R^2}
 =\lim_{R\to\infty}
 \frac{\operatorname{Area}_{g_q}(B_{g_q}(o,R)\cap E_i)}{\pi R^2}
 =1-\alpha_i.
$$
Summing over the ends yields
$\mathcal K_{\mathrm{reg}}=2\pi\bigl(\chi(\Sigma)-\sum_{i=1}^m(1-\alpha_i)\bigr)$.
\end{remark}

\begin{remark}[The positive part of the curvature]
Even under the hypotheses of Theorem~\ref{thm:quantization},
$\int_\Sigma K^+\,\dd V_g$ can exceed $2\pi$.
To see this, choose a smooth radial function $\phi$ supported in
the open unit disk with $|\phi'(t_0)|=1$ for some $0<t_0<1$.
On a disk of radius $r$ take the graph of
$h(\rho)=br\phi(\rho/r)$, where $\rho$ is the planar distance from
the center and $b>0$. Write $D_s$ for the part of the graph
over the disk of radius $s\le r$. Since
$K=h'h''/(\rho(1+(h')^2)^2)$ for $\rho>0$ and $h'(0)=0$, we have
\[
 \int_{D_s}K\,\dd V_g
 =2\pi\int_0^s\frac{h'h''}{(1+(h')^2)^{3/2}}\,\dd\rho
 =2\pi\left(1-\frac{1}{\sqrt{1+h'(s)^2}}\right).
\]
This integral vanishes for $s=r$ and equals
$2\pi(1-(1+b^2)^{-1/2})$ for $s=rt_0$. Each of
$\int_{D_r}K^+\,\dd V_g$ and $\int_{D_r}K^-\,\dd V_g$
is at least the latter quantity. Two disjoint such graphs with
$b=2$ on an otherwise flat plane give $\mathcal K=0$ and
$\int_\Sigma K^+\,\dd V_g\ge4\pi(1-1/\sqrt5)>2\pi$.

Under the same hypotheses, both $\int_\Sigma K^+\,\dd V_g$ and
$\int_\Sigma K^-\,\dd V_g$ can even be infinite. Take disks centered
at $(4j,0)$ with $r_j=j^{-1/4}$ and $b_j=j^{-1/2}$, $j\ge1$.
Each disk contributes at least $c/j$ to each integral for some $c>0$.
The resulting graph $p(x)=(x,h(x))$ is smooth and complete.
On the $j$th disk $|Dh|\le Cb_j$ and $|D^2h|\le Cb_j/r_j$, so
$|A|\to0$ at infinity and
$\int_{\R^2}|Dh|^2\,\dd x\le C\sum_j b_j^2r_j^2<\infty$.
To check the mean-curvature hypothesis, let $p_0(x)=(x,0)$.
In the graph coordinates the vector-valued coefficients
\[
 B^i=\sqrt{\det g}\,g^{ij}\partial_jp-\partial_i p_0
\]
satisfy $|B|\le C|Dh|$. Since
$\sqrt{\det g}\,\mathbf H=\partial_iB^i$, integration by parts
and uniform equivalence of $g$ with the Euclidean metric give
$\mathbf H\in H^{-1}$. In this example $\mathcal K$ is undefined,
yet $\mathcal K_{\mathrm{reg}}=0$.
The oscillation of $u_R^2$ on the $j$th graph is at most $Cr_j/R$,
the signed curvature integral on that disk vanishes, and its absolute
curvature integral is at most $Cb_j^2$ by the bound on $D^2h$. The total error
is bounded by $(C/R)\sum_j r_j b_j^2$, which tends to zero.
\end{remark}

\section{The variational argument}

\subsection{Parabolicity and weak parabolicity}
\label{sec:weak-parabolicity}

Let $(\Sigma,g)$ be a connected, complete, noncompact Riemannian
surface without boundary. For a compact set $C\subset\Sigma$, let
$\mathcal A(C)$ consist of all compactly supported Lipschitz functions
$\phi$ with $0\le\phi\le1$ and $\phi=1$ on a neighborhood of $C$.
By the capacity criterion~\cite[Theorem~5.1]{Grigoryan},
$\Sigma$ is \emph{parabolic} if and only if
$$
 \operatorname{Cap}_g(C)
 =\inf_{\phi\in\mathcal A(C)}\int_\Sigma|\nabla\phi|^2\,\dd V_g=0
 \quad\text{for every compact }C\subset\Sigma.
$$

We call $\Sigma$ \emph{weakly parabolic} with respect to a quadratic
form $\mathcal E$ if there is a constant $M<\infty$ such that for
every compact $C$ some $\phi\in\mathcal A(C)$ satisfies
$\mathcal E[\phi]\le M$. The form may take negative values.

For the Dirichlet integral the two conditions coincide. Indeed, given
the uniform bound $M$, choose $\phi_1,\ldots,\phi_N\in\mathcal A(C)$
with Dirichlet integral at most $M$, each equal to one near the
supports of all preceding cutoffs. Their gradients have disjoint
supports, so their average belongs to $\mathcal A(C)$ and has
Dirichlet integral at most $M/N$.

For $b>0$ consider the quadratic form of $b\Delta_g+K$,
$$
 \mathcal E_b[\phi]=\int_\Sigma
 \bigl(b|\nabla\phi|^2+K\phi^2\bigr)\,\dd V_g.
$$
For surfaces in $\R^3$, Lu and Rowlett~\cite[Definition~3.2]{LR}
define the $\kappa$-capacity of a set as the infimum of $\mathcal E_2$
over smooth compactly supported functions equal to one near the set.
They call a surface \emph{weakly $\kappa$-parabolic} if it is minimal
and parabolic or if some point with $\mathbf H\ne0$ has a neighborhood
of nonpositive $\kappa$-capacity. Here we seek a uniform upper bound
for cutoffs in $\mathcal A(C)$ as $C$ ranges over all compact sets.

\begin{proposition}[Weak parabolicity]\label{prop:weak-parabolicity}
Every connected, complete, noncompact Riemannian surface without
boundary is weakly parabolic with respect to $b\Delta_g+K$ for
$0<b<4$. More precisely, for every compact $C\subset\Sigma$ and
every $\varepsilon>0$ there is a smooth $\phi\in\mathcal A(C)$ with
$$
 0\le\mathcal E_b[\phi]\le 2\pi+\varepsilon.
$$
Both the constant $2\pi$ and the range $0<b<4$ are sharp.
\end{proposition}

\begin{proof}
Suppose first that $\Sigma$ is orientable. Choose an integer $m\ge2$
with $b_m=4-2/m\ge b$. Set $w_R=v_R^m$, where
$v_R=(1-d_g(o,\cdot)/R)_+$. For $\xi(t)=(1-t/R)^m$ on $[0,R]$,
we have $(\xi^2)''=b_m(\xi')^2$. As in~\eqref{eq:radial}, the inequality
of B\'erard and Castillon~\cite[Lemma~2.3, (2.12)]{BC} gives
$$
 \mathcal E_b[w_R]\le\mathcal E_{b_m}[w_R]\le 2\pi .
$$
For a metric induced by a $\mathcal C^2$ immersion, the approximation
used in~\eqref{eq:radial} applies since
$|\nabla w_R|^2=m^2R^{-2}v_R^{2m-2}$ almost everywhere.

Fix $\eta\in\mathcal A(C)$ and put $\phi_R=\eta+(1-\eta)w_R$.
Then $\phi_R\in\mathcal A(C)$ and $\phi_R=w_R$ off
$\operatorname{supp}\eta$. Since $w_R\to1$ in
$W^{1,\infty}_{\mathrm{loc}}$, we obtain
$$
 \mathcal E_b[\phi_R]=\mathcal E_b[w_R]+o(1)\le 2\pi+o(1).
$$

If $\Sigma$ is nonorientable, apply this construction to the inverse
image of $C$ in the orientable double cover $\pi:\widetilde\Sigma\to
\Sigma$. For the resulting cutoff $u$ and the deck involution $\tau$,
define $\phi$ by
$$
 \phi\circ\pi=\left(\frac{u^2+(u\circ\tau)^2}{2}\right)^{1/2}.
$$
Then $\phi\in\mathcal A(C)$. By Cauchy--Schwarz,
$|\nabla(\phi\circ\pi)|^2\le
(|\nabla u|^2+|\nabla(u\circ\tau)|^2)/2$ almost everywhere.
Integrating on the cover gives
$2\mathcal E_b[\phi]\le\widetilde{\mathcal E}_b[u]$, where
$\widetilde{\mathcal E}_b$ is the form on $\widetilde\Sigma$.

In either case choose a cutoff with energy below $2\pi+\varepsilon$.
Local mollification with nonnegative kernels and a partition of unity
give smooth approximations in $H^1$ with support in a fixed compact
set, preserving the bounds $[0,1]$ and the value one near $C$.
Since $K$ is locally bounded, the strict upper bound persists.
If the resulting energy is negative, take a smooth relatively compact
domain containing $C$ and a smooth cutoff equal to one on the domain
and decreasing to zero across an outer collar of width $\delta$.
Rescaling a fixed transition profile gives Dirichlet integral of order
$\delta^{-1}$, while the curvature integral stays bounded. For small
$\delta$ this cutoff has positive energy. The segment joining the two
cutoffs lies in $\mathcal A(C)$ and contains a cutoff of energy zero.

To see that $2\pi$ is sharp, take the plane with the metric
$\dd r^2+f(r)^2\dd\theta^2$, where $f$ is smooth, $f(r)=r$ near
zero, $f''\le0$ and $f$ is constant for large $r$.
Then $K=-f''/f$ has compact
support and $\int_\Sigma K\,\dd V_g=-2\pi\int_0^\infty f''(r)\,\dd r
=2\pi$. For $C=\operatorname{supp}K$ every $\phi\in\mathcal A(C)$
has $\mathcal E_b[\phi]=2\pi+b\|\nabla\phi\|_2^2>2\pi$.

Finally, on the hyperbolic upper half-plane of curvature $-1$, the
unit vector field $X=-y\partial_y$ has divergence one. For $b\ge4$
and $\phi\in\mathcal A(C)$, integration by parts gives
$$
 \mathcal E_b[\phi]\ge\mathcal E_4[\phi]
 =\int_{\mathbb H^2}|2\nabla\phi+\phi X|^2\,\dd V_g
 \ge\operatorname{Area}_g(C).
$$
Taking $C$ to be arbitrarily large closed balls proves the claim.
\end{proof}

\subsection{DEK trial functions and the proof of Theorem~\ref*{thm:main}}
\label{sec:dek}

We return to the connected, complete, noncompact immersed surface
$(\Sigma,g)$ and fix a strictly admissible tube radius $a>0$.

Let $\chi$ be the positive radial first Dirichlet eigenfunction on
$B_a^k$, normalized in $L^2(B_a^k)$. We regard $\chi$ as a function
on each normal fiber. For a compactly supported Lipschitz function
$u$ on $\Sigma$, a vector field $j\in C_c^\infty(\Sigma;\R^n)$,
and $\varepsilon\in\R$, consider the \emph{DEK trial function}
\[
 \Phi_\varepsilon(x,\nu)
 =\bigl(u(x)+\varepsilon\langle j(x),\nu\rangle\bigr)\chi(\nu)
 =u\chi+\varepsilon\psi_j,
\]
where $\ell_j(x,\nu)=\langle j(x),\nu\rangle$ and $\psi_j=\ell_j\chi$.
In codimension one, $\nu=tN(x)$ and
$\ell_j(x,tN)=t\langle j(x),N(x)\rangle$, so the trial function
reduces to the form used by Duclos, Exner, and
Krej\v{c}i\v{r}\'ik~\cite[Theorems~5.1 and~6.2]{DEK}.
In higher codimension, the pairing $\langle j(x),\nu\rangle$
gives the same linear perturbation without choosing a normal frame.

The two terms in $\Phi_\varepsilon$ serve different purposes.
The energy of $u\chi$ involves the Gauss curvature. When $u=1$
near $\operatorname{supp}j$, the mixed term pairs the mean
curvature vector with $j$.

In the horizontal and vertical splitting, $G=g((I-S_\nu)\cdot,
(I-S_\nu)\cdot)\oplus g_{\mathrm{eucl}}$ and
$\dd V_G=J\,\dd V_g\,\dd\nu$, where~\cite[Lemma~1]{LLTubes}
\begin{equation}\label{eq:codimdensity}
 J(x,\nu)=\det(I-S_\nu)=1-\langle\mathbf H(x),\nu\rangle+\det S_\nu.
\end{equation}
Strict admissibility gives the uniform bounds
$(1-a\kappa_\infty)^2\le J\le(1+a\kappa_\infty)^2$.

Let $Q$ be the real bilinear form associated with $\Delta_a-\lambda_1$,
and write $Q(\Phi)=Q(\Phi,\Phi)$. Denote the horizontal and vertical
components of $\nabla_G\Phi$ by $\nabla^h\Phi$ and $\nabla_\nu\Phi$,
respectively. Since $dF(X^h)$ is tangent to the immersed surface
and $dF$ maps vertical vectors into its normal space, these two
subspaces are $G$-orthogonal. Thus no products of horizontal and
vertical derivatives occur, and
\begin{equation}\label{eq:Qsplit}
\begin{aligned}
 Q(\Phi,\Psi)
 &=\int_{\Omega_a}\langle\nabla^h\Phi,\nabla^h\Psi\rangle_G\,\dd V_G\\
 &\quad+\int_{\Omega_a}
 \bigl(\langle\nabla_\nu\Phi,\nabla_\nu\Psi\rangle
       -\lambda_1\Phi\Psi\bigr)\,\dd V_G.
\end{aligned}
\end{equation}

Let $\Delta_\nu^{\mathrm{eucl}}
=-\sum_{\alpha=1}^k\partial_{\nu_\alpha}^2$ denote the nonnegative
Euclidean Laplacian on each normal fiber. In an orthonormal
normal basis $e_1,\dots,e_k$, the Gauss equation and
\eqref{eq:codimdensity} give
\[
 -\tfrac12\Delta_\nu^{\mathrm{eucl}}J
 =\sum_{\alpha=1}^k\det S_{e_\alpha}=K.
\]
Both $u\chi$ and $\psi_j$ belong to $H_0^1(\Omega_a,G)$ by compact
base support and zero fiber trace. On each fiber we use the
radial probability measure $\dd\mu=\chi^2\,\dd\nu$.

\smallskip
\noindent\emph{Horizontal term.}
Normal parallel transport preserves $|\nu|$, so $\nabla^h\chi=0$.
Thus the horizontal energy is
$$
 \int_\Sigma\int_{B_a^k} J|(I-S_\nu)^{-1}\nabla u|_g^2\,\dd\mu\,\dd V_g.
$$
Write $S=S_\nu$ and $r=|\nu|$. If $s,t$ are the eigenvalues of $S$,
then $J(I-S)^{-1}$ has eigenvalues $1-t$ and $1-s$, both less than
$2$. Since $\mu$ is even in $\nu$ and $\|S\|_{\mathrm{op}}\le r/a$,
$$
\begin{aligned}
 \int_{B_a^k} J(I-S)^{-2}\,\dd\mu
 &\le 2\int_{B_a^k}(I-S)^{-1}\,\dd\mu\\
 &=2\int_{B_a^k}(I-S^2)^{-1}\,\dd\mu\\
 &\le 2I+2a^2\int_{B_a^k}\frac{S^2}{a^2-r^2}\,\dd\mu.
\end{aligned}
$$
Indeed, the odd term in $(I-S)^{-1}=(I+S)(I-S^2)^{-1}$ integrates
to zero, and $(I-S^2)^{-1}=I+S^2(I-S^2)^{-1}$.

To bound the last integral, recall that the radial eigenfunction
equation gives
$$
 -\frac{\chi'(r)}r=\lambda_1\int_0^1 t^{k-1}\chi(rt)\,\dd t.
$$
Thus $\chi$ decreases, and so does $-\chi'(r)/r$. Integrating
from $r$ to $a$ gives $\chi(r)\le-(a^2-r^2)\chi'(r)/(2r)$.
For any normal vector $v$, integration by parts now gives
$$
 \int_{B_a^k}\frac{\langle v,\nu\rangle^2}{a^2-r^2}\,\dd\mu
 \le -\frac14\int_{B_a^k}\langle v,\nu\rangle
                  \partial_v(\chi^2)\,\dd\nu
 =\frac{|v|^2}{4}.
$$
For any orthonormal basis $X,Y$ of $T_x\Sigma$, apply this estimate
to $v=A(X,X)$ and $v=A(X,Y)$. Adding gives
$$
 \int_{B_a^k}\frac{|SX|^2}{a^2-r^2}\,\dd\mu
 \le\frac{|A(X,X)|^2+|A(X,Y)|^2}{4}
 \le\frac{\kappa_\infty^2}{2}.
$$
Thus the horizontal energy is at most $b\|\nabla u\|_2^2$, where
$$
 b=2+a^2\kappa_\infty^2<3.
$$

\smallskip
\noindent\emph{Vertical term.}
For later use, let $\ell$ be any affine function on a fiber.
Testing $\Delta_\nu^{\mathrm{eucl}}\chi=\lambda_1\chi$ against
$J\ell\chi$ and integrating by parts gives
$$
\begin{aligned}
 &\int_{B_a^k}\bigl(\langle\nabla_\nu\chi,\nabla_\nu(\ell\chi)\rangle
                  -\lambda_1\ell\chi^2\bigr)J\,\dd\nu\\
 &\quad=-\frac12\int_{B_a^k}\ell\langle\nabla_\nu(\chi^2),
                                     \nabla_\nu J\rangle\,\dd\nu
 =\frac12\int_{B_a^k}\operatorname{div}_\nu(\ell\nabla_\nu J)\,\dd\mu.
\end{aligned}
$$
The integrand $2K\ell+\langle\nabla_\nu\ell,\nabla_\nu J\rangle$
is affine, so its average is its value at the origin. Since
$\nabla_\nu J(x,0)=-\mathbf H(x)$, the last expression equals
$$
 K\ell(0)-\tfrac12\langle\mathbf H,\nabla_\nu\ell\rangle.
$$
Taking $\ell=1$ gives $K$ on each fiber. Multiplying by $u^2$ and
adding the horizontal estimate, we obtain
\begin{equation}\label{eq:baseQ}
 Q(u\chi)\le b\|\nabla u\|_2^2+\int_\Sigma Ku^2\,\dd V_g
 =\mathcal E_b[u].
\end{equation}

By symmetry and bilinearity,
\begin{equation}\label{eq:expand}
 Q(u\chi+\varepsilon\psi_j)
 =Q(u\chi)+2\varepsilon Q(u\chi,\psi_j)
  +\varepsilon^2 Q(\psi_j).
\end{equation}

Suppose that $\operatorname{supp}j$ is contained in the interior
of $\{u=1\}$. The horizontal mixed term vanishes since
$\nabla^h u$ and $\nabla^h\psi_j$ have disjoint supports.
For the vertical term take $\ell=\ell_j$. Then $\ell_j(x,0)=0$ and
$\nabla_\nu\ell_j$ is the normal projection of $j$. Since $uj=j$, we obtain
\begin{equation}\label{eq:mixed}
\begin{aligned}
 Q(u\chi,\psi_j)
 &=-\frac12\int_\Sigma\langle\mathbf H,j\rangle\,\dd V_g.
\end{aligned}
\end{equation}
Finally, the Weingarten formula gives
$X^h\ell_j=\langle D_Xj,\nu\rangle-\langle j,dp(S_\nu X)\rangle$.
Since $|X^h|_G\ge(1-a\kappa_\infty)|X|_g$, the product rule gives
\[
 |\nabla^h\psi_j|_G\le
 \frac{a\chi}{1-a\kappa_\infty}(|Dj|_g+\kappa_\infty|j|),
 \qquad
 |\nabla_\nu\psi_j|\le |j|(\chi+a|\nabla_\nu\chi|).
\]
On each fiber, $\|\chi\|_2^2=1$ and
$\|\nabla_\nu\chi\|_2^2=\lambda_1$. Squaring and integrating these bounds
and using the uniform upper bound for $J$, we obtain for some constant $C_a$ independent of $j$
\begin{equation}\label{eq:jtQ}
 Q(\psi_j)\le q_a[\psi_j]\le C_a\|j\|_{H^1(\Sigma,g;\R^n)}^2.
\end{equation}

\noindent\emph{Remark.}
With a more precise horizontal estimate one can take $b=2$
in~\eqref{eq:baseQ} and use $2\Delta_g+K$ as in the introduction.
Indeed, in a principal frame the even part of $J(I-S)^{-2}$ is
$(1-\det S)(I-S^2)^{-1}$. Since
$|\det S|\le\tfrac12\operatorname{tr}(S^2)$, the preceding estimate
applied to both $X$ and $Y$ bounds the fiber integral by
$(1+a^2\kappa_\infty^2)I$. We use the simpler estimate above
because the radial cutoff argument below only requires $b<3$.

\begin{proof}[Proof of Theorem~\ref{thm:main}]
The uniform bounds for $J$ and the fiber Poincar\'e inequality
give a strictly positive lower bound for $\Delta_a$.
If a trial function $\Phi\in H_0^1(\Omega_a,G)$ satisfies $Q(\Phi)<0$,
then the Rayleigh principle gives
\[
 0<\inf\sigma(\Delta_a)
 \le \frac{q_a[\Phi]}{\|\Phi\|_{L^2(\Omega_a,G)}^2}
 <\lambda_1.
\]
This proves the first assertion once we find such a $\Phi$.
If $\inf\sigma_{\ess}(\Delta_a)=\lambda_1$, the same inequality
places the bottom of the spectrum strictly below the essential
spectrum, so it is an isolated eigenvalue of finite multiplicity.

Write $B[u]=\mathcal E_b[u]$ for the quadratic form of
$b\Delta_g+K$. By~\eqref{eq:baseQ}, $Q(u\chi)\le B[u]$.
For the radial cutoffs $u_R$, multiplying~\eqref{eq:radial}
by $b/3$ gives
$$
 B[u_R]\le\frac{2\pi b}{3}
 +\left(1-\frac b3\right)\int_\Sigma Ku_R^2\,\dd V_g.
$$

We first describe how to obtain infinitely many eigenvalues.
It suffices to find a negative trial function supported over the
complement of each prescribed compact set $C\subset\Sigma$.
Indeed, by successively enlarging $C$ to contain all previous
base supports, we obtain trial functions with disjoint supports.
Locality makes $Q$ negative definite on every finite span of
these functions. The min--max principle then gives the conclusion
when $\inf\sigma_{\ess}(\Delta_a)=\lambda_1$.

Choose $v\in C_c^\infty(\Sigma)$ with $0\le v\le1$ and $v=1$ near $C$.
If $w\in\mathcal A(\operatorname{supp}v)$, then $(1-v)w=w-v$ and
\begin{equation}\label{eq:inner}
 B[(1-v)w]=B[w]+D_v,\qquad
 D_v=B[v]-2\int_\Sigma Kv\,\dd V_g.
\end{equation}
For $w=u_R$ the same identity holds up to $o(1)$ since
$u_R\to1$ in $W^{1,\infty}$ on $\operatorname{supp}v$.

\smallskip
\noindent\emph{Case 1. $K^+\in L^1$ and $\int_\Sigma K^-\,\dd V_g=+\infty$.}
Since $u_R^2\uparrow1$, monotone convergence gives
\[
 \int_\Sigma Ku_R^2\,\dd V_g
 \le\int_\Sigma K^+\,\dd V_g-\int_\Sigma K^-u_R^2\,\dd V_g
 \longrightarrow-\infty.
\]
Since $1-b/3>0$, we have $B[u_R]\to-\infty$.
By~\eqref{eq:inner}, $u=(1-v)u_R$
satisfies $Q(u\chi)<0$ for large $R$ and vanishes near $C$.
This proves the assertion in~\textup{(i)}.

\smallskip
\noindent\emph{Case 2. $\mathbf H\notin H^{-1}$.}
This includes~\textup{(ii)} by Corollary~\ref{thm:dual}.
By the cutoff argument in the proof of that corollary, the
exterior pairing is unbounded outside every compact set.
Fix $\varepsilon>0$ and choose a real
$j\in C_c^\infty(\Sigma\setminus\operatorname{supp}v;\R^n)$
with $\|j\|_{H^1(\Sigma,g;\R^n)}=1$ and
\[
 \int_\Sigma\langle\mathbf H,j\rangle\,\dd V_g
 >2\pi+\varepsilon+D_v+C_a.
\]
Since $0<b<3<4$, Proposition~\ref{prop:weak-parabolicity} gives
$w\in\mathcal A(\operatorname{supp}v\cup\operatorname{supp}j)$
with $B[w]\le2\pi+\varepsilon$. Then $u=(1-v)w$ equals one near
$\operatorname{supp}j$ and vanishes near $C$.
By~\eqref{eq:baseQ}--\eqref{eq:jtQ} and~\eqref{eq:inner},
\[
 Q(u\chi+\psi_j)\le B[w]+D_v-\int_\Sigma\langle\mathbf H,j\rangle\,\dd V_g+C_a<0.
\]
Again the trial function is supported over the complement of $C$.

\smallskip
\noindent\emph{Remaining case.}
We may now assume $\mathbf H\in H^{-1}$. Since $A$ is bounded,
\eqref{eq:Alocal} holds and Lemma~\ref{lem:comparison}
gives a smooth immersion $q$ with
$K_q^+\in L^1(g_q)$. This step also covers the situation in which
both $\int_\Sigma K^+\,\dd V_g$ and $\int_\Sigma K^-\,\dd V_g$
are infinite. If $\int_\Sigma K_q^-\,\dd V_{g_q}=+\infty$, then
the lemma gives $\int_\Sigma Ku_R^2\,\dd V_g\to-\infty$.
We conclude as in Case~1.

Suppose therefore that $K_q^-\in L^1(g_q)$. By
Lemmas~\ref{lem:comparison} and~\ref{lem:finite-energy},
$A_q\in L^2(g_q)$, the area growth of $(\Sigma,g)$ is quadratic,
and $\int_\Sigma K_q\,\dd V_{g_q}\le0$.
For $R>1$ let $w_R$ equal one on $B_g(o,R)$ and zero outside
$B_g(o,R^2)$, interpolating linearly in $\log d_g(o,\cdot)$
on the intervening annulus. Summing over dyadic annuli gives
$\|\nabla w_R\|_2^2=O(1/\log R)$. Since $A$ is bounded,
$dq-dp\in L^2\cap L^\infty$ and $A_q\in L^2(g_q)$,
the one-form $\eta$ constructed in the proof of
Lemma~\ref{lem:comparison} belongs to $L^2(g)$ by~\eqref{eq:trans}.
Thus
\[
 \left|\int_\Sigma Kw_R^2\,\dd V_g-
             \int_\Sigma K_qw_R^2\,\dd V_{g_q}\right|
 \le2\|\eta\|_2\|\nabla w_R\|_2\longrightarrow0.
\]
By dominated convergence for $K_q$,
\[
 B[w_R]\longrightarrow\int_\Sigma K_q\,\dd V_{g_q}\le0.
\]
If the limit is negative, $Q(w_R\chi)<0$ for large $R$.

If the limit is zero, then $\mathbf H\not\equiv0$.
Otherwise $K=-|A|^2/2$ and Lemma~\ref{lem:comparison} would give
\[
 -\tfrac12\int_\Sigma |A|^2\,\dd V_g
 =\lim_{R\to\infty}\int_\Sigma Ku_R^2\,\dd V_g
 =\int_\Sigma K_q\,\dd V_{g_q}=0
\]
by monotone convergence, contrary to $A\not\equiv0$.
Choose a real $j\in C_c^\infty(\Sigma;\R^n)$ with
$M=\int_\Sigma\langle\mathbf H,j\rangle\,\dd V_g>0$.
For all sufficiently large $R$, $w_R=1$ near $\operatorname{supp}j$.
Equations~\eqref{eq:expand}--\eqref{eq:jtQ} give
\[
 Q(w_R\chi+\varepsilon\psi_j)
 \le B[w_R]-\varepsilon M+
 C_a\varepsilon^2\|j\|_{H^1(\Sigma,g;\R^n)}^2.
\]
First fix $\varepsilon>0$ small enough to make the last two terms
sum to a negative number. Then take $R$ large enough to make
the right-hand side negative. This completes the proof.
\end{proof}

The last step follows the variational method introduced by
Duclos, Exner, and Krej\v{c}i\v{r}\'ik~\cite{DEK}, extended by
Carron, Exner, and Krej\v{c}i\v{r}\'ik~\cite{CEK}, and generalized
to arbitrary codimension by Lin and Lu~\cite[Theorem~2]{LLTubes}.

\subsection{The essential spectrum and the proof of Corollary~\ref*{cor:quantum-layer}}
\label{sec:essential}

We now assume that $|A|\to0$ at infinity. We show in every codimension
that
\[
 \sigma_{\ess}(\Delta_a)=[\lambda_1,\infty).
\]
By~\eqref{eq:codimdensity}, $J(x,\nu)\to1$ uniformly for $|\nu|<a$
as $x$ tends to infinity. Given $0<\delta<1$, choose a compact
$C\subset\Sigma$ such that $1-\delta\le J\le1+\delta$ over
$\Sigma\setminus C$. Let $D$ be a smooth relatively compact domain
containing $C$. On the part of the tube over $\Sigma\setminus D$,
the fiber Poincar\'e inequality gives
\[
 \int |\nabla_G\Phi|_G^2\,\dd V_G
 \ge \frac{1-\delta}{1+\delta}\,\lambda_1\int |\Phi|^2\,\dd V_G
\]
for every $H^1$ function vanishing on the fiber boundary, with no
condition over $\partial D$. Since the interior part has compact
resolvent, Neumann bracketing gives the same lower bound for the
bottom of the essential spectrum.
Letting $\delta\downarrow0$ yields
$\inf\sigma_{\ess}(\Delta_a)\ge\lambda_1$
as in~\cite[Theorem~1]{LLTubes}.

For the reverse inclusion, choose disjoint balls
$B_j=B_g(x_j,4R_j)$ escaping to infinity with $R_j\to\infty$
and $R_j\sup_{B_j}|A|\to0$. This is possible by choosing $R_j$
first and then taking $x_j$ sufficiently far out.
By Lemma~\ref{lem:graphs}, $Df_j\to0$ in $C^1$ for the graphs $f_j$.
Orthonormalizing $(-(Df_j)^T e_\alpha,e_\alpha)$ for the standard
basis of $\R^k$ gives a normal frame converging in $C^1$ to
$(0,e_\alpha)$. Since $a$ is fixed, $G$ converges uniformly
to the Euclidean product metric
on $D_{R_j}\times B_a^k$. For $\lambda=\lambda_1+|\xi|^2$,
$\xi\in\R^2$, take $\zeta\in C_c^\infty(D_1)$ with $\|\zeta\|_2=1$ and
extend $\Phi_j(y,\nu)=R_j^{-1}\zeta(y/R_j)e^{i\xi\cdot y}\chi(\nu)$ by zero.
In the product metric these functions have $L^2$ norm one and bounded
$H^1$ norms. Differentiating the cutoff gives
$\|(\Delta_{\mathrm{prod}}-\lambda)\Phi_j\|_2=O(R_j^{-1})$.
Since the inverse metrics and volume densities converge uniformly,
$\|\Phi_j\|_{L^2(G)}\to1$ and $(\Delta_a-\lambda)\Phi_j\to0$
in the dual of $H_0^1(\Omega_a,G)$ by Cauchy--Schwarz, with
$\Delta_a$ acting through its form.
Their supports escape to infinity. The form version of Weyl's
criterion~\cite[Theorem~5 and proof of Theorem~2]{KL} gives
$[\lambda_1,\infty)\subset\sigma_{\ess}(\Delta_a)$.

\begin{proof}[Proof of Corollary~\ref{cor:quantum-layer}]
Since $|A|\to0$ at infinity, $A$ is bounded and the preceding
argument gives $\inf\sigma_{\ess}(\Delta_a)=\lambda_1$.
For $n=3$ the normal fiber is $(-a,a)$, so
$\lambda_1=\pi^2/(4a^2)$. Theorem~\ref{thm:main} now gives a
bound state below this threshold.
\end{proof}

\medskip
\noindent\textbf{Related work.}
During the preparation of this paper, we became aware of a recent
preprint by Felix Dongting Fei,
\emph{The Lu--Rowlett Conjecture on Signed Mean Curvature at Infinity},
available on alphaXiv
(\url{https://www.alphaxiv.org/abs/2612.lu-rowlett-signed-mean-curvature}).
In this work, Fei proves Conjecture 3 of Lu and Rowlett for embedded
surfaces in $\mathbb{R}^3$ using a conformal rescaling argument
based on a monodromy obstruction for the limiting harmonic immersion.

Our Theorem~\ref{thm:main} is more general than Fei's result.

\end{document}